\documentclass[12pt]{article}

\usepackage{amsfonts,amsthm}
\usepackage{amsmath}
\usepackage{amssymb}
\usepackage{booktabs}
\usepackage[hidelinks]{hyperref}
\DeclareMathOperator{\Irr}{Irr}
\DeclareMathOperator{\Hom}{Hom}
\newcommand{\NV}{\mathcal N(V)}
\newcommand{\sym}{\operatorname{Sym}}
\usepackage{enumerate}
\usepackage{mathtools}
\usepackage{xcolor}

\newtheorem{thm}{Theorem}[section]

\newtheorem{lemma}[thm]{Lemma}
\newtheorem{cor}[thm]{Corollary}
\newtheorem{pro}[thm]{Proposition}
\newtheorem{example}[thm]{Example}
\newtheorem{definition}[thm]{Definition}

\newtheorem{remark}[thm]{Remark}

\allowdisplaybreaks

\newcommand{\ncom}{\newcommand}

\ncom{\C}{\mathbb{C}}
\ncom{\Z}{\mathbb{Z}}
\ncom{\Grpn}{G(r,p,n)}
\ncom{\Drpn}{\mbox{D}(r,p,n)}
\ncom{\tabx}{\mbox{tab}_G} 
\ncom{\Y}{{\cal Y}}
\ncom{\Pa}{{\cal P}}
\ncom{\La}{\lambda}
\ncom{\tla}{\tilde{\La}}
\ncom{\ta}{\tilde{\alpha}}
\ncom{\tm}{\tilde{\mu}}

\title{\Large\bfseries Polynomial models for complex reflection groups}
\author{Shripad M. Garge and Ashish Mishra}
\newcommand{\Addresses}{{
		\bigskip
		\footnotesize
		
		\textsc{SMG: Department of Mathematics, Indian Institute of Technology Bombay,}\\
		\hspace*{\parindent}\textsc{Powai, Mumbai. 400076. INDIA.}\par\nopagebreak
		\textit{E-mail addresses}: \texttt{shripad@math.iitb.ac.in, smgarge@gmail.com}
		
		\medskip
		
		\textsc{AM: The LNM Institute of Information Technology, Jaipur-302031. INDIA.}\par\nopagebreak
		\textit{E-mail addresses}: \texttt{ashishmsr84@gmail.com, ashish.mishra@lnmiit.ac.in}
		
}}

\begin{document}
	\date{}
	\maketitle

	\begin{abstract} 
		We determine the possible multiplicities of irreducible representations in the polynomial model associated with the natural representation of the complex reflection group \(G(r,p,n)\). 
		For \(n\geq2\), the largest multiplicity is \(\gcd(p,n)\), except when \(r=p\) and \(n\) divides \(p\), in which case it is \(n-1\). 
		We prove that every positive integer up to the largest multiplicity occurs. 
		Consequently, the polynomial model is a Gelfand model for $\Grpn$ if and only if \(\gcd(p,n)=1\) or \(n=2\) and \(r=p\). 
		We also determine the exceptional complex reflection groups for which the polynomial model is a Gelfand model.
	\end{abstract}
	
	
	
	\section{Introduction}
	
	Let $G$ be a finite group. A \emph{Gelfand model} for $G$ is a complex
	representation of $G$ in which every irreducible representation of $G$
	occurs with multiplicity one. Given a faithful complex representation
	$V$ of $G$, one may ask whether a Gelfand model for $G$ can be
	constructed inside the algebra of polynomial functions on $V$.
	
	Let $S_k$ denote the space of homogeneous polynomial functions of degree
	$k$ on $V$. Every irreducible representation $U$ of $G$ occurs in some
	$S_k$. Let $b(U)$ be the least such $k$. If we choose one copy of $U$
	in $S_{b(U)}$ for each $U$ and take their direct sum, we obtain a
	Gelfand model for $G$. When can we dispense with these choices? More precisely, does $U$ occur with multiplicity one in $S_{b(U)}$ for every irreducible representation $U$ of $G$?
	
	This question arises naturally in the study of polynomial models.
	The polynomial model $\mathcal N(V)$ is the common kernel of the
	$G$-invariant differential operators of negative degree on the algebra
	of polynomial functions on $V$. The construction was studied for the
	classical Weyl groups by Aguado and Araujo in \cite{AA}, Araujo in \cite{A}
	and Araujo and Bige\'on in \cite{AB}. Garge and Oesterl\'e (\cite[Theorem~2.4]{GO})
	proved that $\mathcal N(V)$ is the direct sum, over all $U$, of the
	entire $U$-isotypic component of $S_{b(U)}$. Thus the question above is
	equivalent to asking whether $\mathcal N(V)$ is a Gelfand model for $G$.
	
	For an irreducible finite Coxeter group with its reflection representation,
	Garge and Oesterl\'e (\cite[Theorem~4.1]{GO}) answered this question in the affirmative
	except in types $D_{2l}$ $(l\geq2)$, $E_7$ and $E_8$. Consider, for
	instance, the Weyl groups of types $B_n$ and $D_n$. For $B_n$ the
	polynomial model is a Gelfand model for every $n$, whereas for $D_n$
	with $n\geq4$ it is a Gelfand model precisely when $n$ is odd. Since these groups are
	$G(2,1,n)$ and $G(2,2,n)$, respectively, it is natural to ask what
	role the parameters $r,p,n$ play in the corresponding question for
	$G(r,p,n)$.

	In this paper we consider the finite complex reflection groups.
	We also ask how large the multiplicity of an irreducible representation
	in the polynomial model can be. Let $p$ divide $r$ and let $V$ be the
	natural representation of $\Grpn$ on $\C^n$. We denote by $M(r,p,n)$
	the largest multiplicity of an irreducible representation of $\Grpn$
	in $\mathcal N(V)$. Our main result is the following.
	
	\medskip
	\noindent\textbf{Theorem A} (Theorem~\ref{maximum}).
	\emph{For $n\geq2$, we have}
	\[
	M(r,p,n)=
	\begin{cases}
		n-1, & \text{if } r=p \text{ and } n\mid p,\\[2pt]
		\gcd(p,n), & \text{otherwise}.
	\end{cases}
	\]
	
	For example, when $n\geq2$, the largest multiplicity for $G(n,n,n)$ is $n-1$,
	whereas for $G(2n,n,n)$ it is $n$. In particular, the multiplicities
	in the polynomial models of finite complex reflection groups are
	unbounded. On the other hand, whenever the polynomial model for
	$\Grpn$ fails to be a Gelfand model, some irreducible representation
	occurs in it with multiplicity exactly two (Proposition~\ref{two}).
	
	The case $n=1$ is immediate since the group is cyclic and each $S_k$
	is one-dimensional. We therefore obtain the following classification
	from Theorem~A and the calculation for the exceptional groups. We use
	the numbering of Shephard and Todd (\cite{ST}).
	
	\medskip
	\noindent\textbf{Theorem B} \textup{(Corollary~\ref{classification}
		and Theorem~\ref{exceptionalthm}).}
	\begin{enumerate}[\upshape(i)]
		\item \emph{The polynomial model for \(G(r,p,n)\) is a Gelfand model if and only if}
		\[
		\gcd(p,n)=1
		\quad\text{or}\quad
		n=2\text{ and }r=p.
		\]
		
		\item \emph{For an exceptional group $G_k$, the polynomial model
			associated to its reflection representation is a Gelfand model if and
			only if}
		\[
		k\in\{4,6,8,12,13,14,20,22,23,24,28,30,35\}.
		\]
	\end{enumerate}
	
	It is instructive to compare Theorem~B with the results on involution
	models. For the symmetric groups and the classical Weyl groups, see \cite{B,IRS}.
	In a generalized involution model one obtains the Gelfand character by
	inducing linear characters from twisted centralizers, one for each
	twisted conjugacy class of generalized involutions. 
	For \(G(r,p,n)\) with \(n\geq2\), Marberg (\cite{Marberg}) proves that the condition \(\gcd(p,n)=1\) is sufficient for the existence of a generalised involution model. For \(n\geq3\), this condition is also necessary. For \(n=2\) and \(p\) even, his condition is that \(r/p\) be odd, whereas ours is that \(r/p=1\).
	For instance, $G(6,2,2)$
	admits a generalized involution model, although its polynomial model
	contains an irreducible representation with multiplicity two. Among
	the exceptional groups, only $G_{23}$ admits a generalized involution
	model (\cite{Marberg}).
	
	We indicate how the integer $\gcd(p,n)$ enters the proof. The
	multiplicity of $U$ at its first occurrence is the coefficient of the
	lowest-degree term of its fake degree. For $G(r,1,n)$ this coefficient
	is always one. On passing to $\Grpn$, several irreducible representations
	of $G(r,1,n)$ may have the same restriction. We must therefore count
	how many \emph{distinct} representations with this restriction have the
	least degree of first occurrence.
	
	The representations in question are indexed by cyclic shifts of an
	$r$-tuple of partitions. Put $m=r/p$ and arrange the partitions in $p$
	rows of $m$ entries each. Let $A_j$ be the number of boxes in row $j$,
	numbering the rows from zero. If $b_j$ is the degree of first occurrence
	after moving the first $j$ rows to the end, the formulae of Malle in \cite{Malle95,Malle99} give
	\[
	b_{j+1}-b_j=m(pA_j-n).
	\]
	It follows that $b_{j+k}=b_j$ only if $p$ divides $kn$. Thus at most
	$\gcd(p,n)$ indices in $\{0,\ldots,p-1\}$ can give the minimum. The row sums determine
	these indices, but to decide whether two shifts give the same
	representation we must look at the partitions themselves. Suppose, for
	instance, that $r=p$ and $n\mid p$. There is only one column. If $n$
	indices give the minimum, they are spaced $q=p/n$ rows apart. Each
	interval of $q$ rows starting at a minimum must contain just one box,
	in its first row. 
	Consequently, the resulting \(r\)-tuple is fixed by \(\tau^q\), and all \(n\) minimising shifts give the same representation.
	This explains the exception in Theorem~A.
	
	We recall the results on polynomial models and fake degrees in
	Section~\ref{pre}. The proof of Theorem~A and the constructions realising
	the required multiplicities occupy Section~\ref{multiplicities}.
	We compare the results of \cite[Theorem~4.1]{GO} for the real exceptional
	groups with the fake-degree calculations for all thirty-four groups in
	Section~\ref{exceptional}.
	
	\section{Preliminaries}\label{pre}
	\subsection{Polynomial models}\label{polymod}
	We recall the construction of the polynomial model following \cite{GO}.
	Let $V$ be a faithful complex representation of a finite group $G$ and let
	$S=\sym(V^*)$ be the algebra of polynomial functions on $V$. We denote
	its homogeneous component of degree $k$ by $S_k$. The action of $G$ on
	$S$ induces an action on the Weyl algebra $\mathcal W$ of differential
	operators with polynomial coefficients. Explicitly,
	\[
	(g\cdot P)(v)=P(g^{-1}v),\qquad
	(g\cdot D)(P)=g\cdot(D(g^{-1}\cdot P)).
	\]
	Choose coordinates $x_1,\ldots,x_n$ on $V$ and write
	$\partial_i=\partial/\partial x_i$. The generators of $\mathcal W$ satisfy
	\[
	[x_i,x_j]=[\partial_i,\partial_j]=0,\qquad [\partial_i,x_j]=\delta_{ij}.
	\]
	Every $D\in\mathcal W$ has a unique expression as a finite sum
	$\sum_{a,b}c_{a,b}x^a\partial^b$, where $a,b\in\Z_{\geq0}^n$.
	We put $|a|=\sum_i a_i$ and use the usual multi-index notation.
	
	\begin{definition}
		For $D\ne0$, put $\deg D=\max\{|a|-|b|:c_{a,b}\ne0\}$ and set
		$\deg 0=-\infty$. Let $\mathcal D_-=\{D\in\mathcal W^G:\deg D<0\}$.
		The \emph{polynomial model} for $G$ associated to $V$ is the $G$-module
		\[
		\NV=\{P\in S:D(P)=0\text{ for every }D\in\mathcal D_-\}.
		\]
	\end{definition}
	
	Every irreducible representation $U$ of $G$ occurs in some $S_k$
	(\cite[Lemma 2.1]{GO}). Write $S_k[U]$ for the $U$-isotypic component
	of $S_k$ and put
	\[
	b(U)=\min\{k:S_k[U]\ne0\},\qquad
	a(U)=\dim\Hom_G(U,S_{b(U)}).
	\]
	Here and below $\Irr(G)$ denotes a set of representatives of the
	isomorphism classes of irreducible complex representations of $G$.
	
	\begin{thm}[Garge--Oesterl\'e {\cite[Theorem~2.4 and Corollary~2.5]{GO}}]\label{first}
		We have
		\[
		\NV=\bigoplus_{U\in\Irr(G)} S_{b(U)}[U].
		\]
		In particular, $\NV$ is a Gelfand model if and only if $a(U)=1$
		for every $U\in\Irr(G)$.
	\end{thm}
	
	Thus it is natural to ask how large the multiplicity at the first
	occurrence can be. We write
	\[
	M(G,V)=\max_{U\in\Irr(G)}a(U).
	\]
	
	\subsection{Complex reflection groups}\label{crg}
	A reflection is a nonidentity linear transformation of finite order
	whose fixed space has codimension one. A finite subgroup of
	$\mathrm{GL}(V)$ generated by reflections is a finite complex reflection
	group. The classification of Shephard and Todd (\cite{ST}) gives the
	infinite families and thirty-four exceptional irreducible groups.
	
	Let $r,p,n$ be positive integers with $p\mid r$ and put $m=r/p$.
	Fix a primitive $r$-th root of unity $\zeta$. The wreath product
	$G(r,1,n)=\Z_r^n\rtimes \mathfrak{S}_n$, where $\Z_r=\langle\zeta\rangle$,
	acts on $V=\C^n$ by monomial matrices. The kernel of the surjection
	\[
	G(r,1,n)\longrightarrow\Z_p,\qquad
	(\zeta^{i_1},\ldots,\zeta^{i_n};\pi)\longmapsto
	\zeta^{m(i_1+\cdots+i_n)}
	\]
	is $\Grpn$. Thus $\Grpn$ is normal of index $p$ in $G(r,1,n)$.
	We always use this natural representation and write $M(r,p,n)$ for
	$M(\Grpn,V)$. This convention includes the cyclic groups in dimension
	one and the permutation representation of $G(1,1,n)=\mathfrak{S}_n$.
	
	Let $\Pa$ be the set of partitions, including the empty partition
	$\varnothing$. For $\lambda\in\Pa$, let $|\lambda|$ denote its size.
	Put
	\[
	\Pa(r,n)=\left\{\alpha=(\alpha_0,\ldots,\alpha_{r-1})\in\Pa^r:
	\sum_{i=0}^{r-1}|\alpha_i|=n\right\}.
	\]
	The irreducible representations $V_\alpha$ of $G(r,1,n)$ are indexed by
	$\alpha\in\Pa(r,n)$ (\cite[Chapter I, Appendix B]{M95}, \cite{MS16}).
	We number the characters of $\mu_r$ so that the $i$-th character sends
	$\zeta$ to $\zeta^{-i}$, in accordance with the action on polynomial
	functions. In particular, in dimension one the coordinate function has
	colour $1$ modulo $r$.

	Define the shift map $\tau(\alpha_0,\ldots,\alpha_{r-1})=
	(\alpha_{r-1},\alpha_0,\ldots,\alpha_{r-2})$. The group
	$C_p=\langle\tau^m\rangle$ has order $p$. Write
	\[
	\ta=C_p\alpha,\qquad S_p(\alpha)=\operatorname{Stab}_{C_p}(\alpha),
	\qquad s_p(\alpha)=|S_p(\alpha)|.
	\]
	One can describe $\ta$ by an $(m,p)$-necklace. Arrange the components
	of $\alpha$ in an array with $p$ rows and $m$ columns, placing
	$\alpha_{jm+i}$ in row $j$ and column $i$, starting with row and column
	zero. Read each column cyclically. The operation $\tau^m$ rotates all
	the columns simultaneously by one place. The orbit $\ta$ records the
	array up to this simultaneous rotation.
	
	\begin{example}\label{array}
		For $r=6$, $p=3$ and $\alpha=((2),(1),\varnothing,(1,1),(3),\varnothing)$,
		the array is
		\[
		\begin{array}{@{}cccc@{}}
			\toprule
			\textnormal{Row }j & \textnormal{Column }0 & \textnormal{Column }1 & \textnormal{Number of boxes}\\
			\midrule
			0&(2)&(1)&3\\
			1&\varnothing&(1,1)&2\\
			2&(3)&\varnothing&3\\
			\bottomrule
		\end{array}
		\]
		The two columns give the two necklaces. The row sums will occur in
		the proof of Theorem~\ref{maximum}.
	\end{example}
	
	We recall the following consequence of Clifford theory
	(\cite{BB07,MS,MY98,S89}). Tensoring with the linear characters of the
	cyclic quotient permutes the labels in the orbit $\ta$.
	
	\begin{thm}\label{cliff}
		The restrictions of $V_\alpha$ and $V_\beta$ to $\Grpn$ have a common
		irreducible constituent if and only if $\ta=\widetilde\beta$. In this
		case their restrictions are isomorphic. The restriction of $V_\alpha$
		is a multiplicity-free sum of $s_p(\alpha)$ irreducible representations.
		After a choice of labelling these constituents may be denoted by
		$V_{(\ta,\omega)}$, where $\omega\in\Hom(S_p(\alpha),\C^\times)$
		is a linear character of the stabilizer.
		Every irreducible representation of $\Grpn$ arises in this way.
	\end{thm}
	
	\subsection{Fake degrees}\label{fd}
	Let $G$ be a finite complex reflection group on $V$. Write $S^G_+$
	for the ideal of $S^G$ consisting of invariants with zero constant term.
	The coinvariant algebra of $G$ is $\overline S=S/SS^G_+$.
	By the invariant theory of finite reflection groups (\cite{Chev,ST}),
	$S^G$ is a polynomial algebra on homogeneous generators of degrees
	$d_1,\ldots,d_n$, and we have a graded $G$-module isomorphism
	\[
	S\simeq S^G\otimes\overline S.
	\]
	Moreover, $\overline S$ affords the regular representation of $G$.
	For $U\in\Irr(G)$ its \emph{fake degree} is
	\[
	R_U(x)=\sum_{k\geq0}\dim\Hom_G(U,\overline S_k)x^k.
	\]
	The above decomposition gives
	\begin{equation}\label{series}
		\sum_{k\geq0}\dim\Hom_G(U,S_k)x^k
		=\frac{R_U(x)}{\prod_{i=1}^n(1-x^{d_i})}.
	\end{equation}
	The denominator has constant term one. Hence $R_U(x)$ begins with
	$a(U)x^{b(U)}$. By Theorem~\ref{first}, the polynomial model is a Gelfand
	model precisely when every fake degree has lowest coefficient one.
	
	For a partition $\lambda=(\lambda_1,\ldots,\lambda_l)$ in decreasing
	order, allowing equal parts, put
	\[
	b(\lambda)=\sum_{j=1}^l(j-1)\lambda_j,\qquad
	T(\lambda)=\{\lambda_j+l-j:1\leq j\leq l\}.
	\]
	For a finite set $T$ of positive integers, put
	\[
	\Delta(T,x)=\prod_{\substack{a,b\in T\\a>b}}(x^a-x^b),
	\qquad \Theta(T,x)=\prod_{a\in T}\prod_{h=1}^a(x^h-1).
	\]
	As usual, an empty product is taken to be one. 
	Given $\alpha\in\Pa(r,n)$, let $n_i=|\alpha_i|$,
	let $l_i$ be the number of parts of $\alpha_i$, and put $T_i=T(\alpha_i)$.
	We write $R_\alpha$ for the fake degree of $V_\alpha$.
	
	\begin{thm}[Malle {\cite[English translation, (2.9)--(2.11)]{Malle95}}]\label{malle}
		For $G(r,1,n)$ we have
		\[
		R_\alpha(x)=\prod_{h=1}^n(x^{rh}-1)
		\prod_{i=0}^{r-1}
		\frac{x^{i n_i}\Delta(T_i,x^r)}
		{x^{r\binom{l_i}{3}}\Theta(T_i,x^r)}.
		\]
	\end{thm}
	
	\begin{lemma}\label{initial}
		Put $B(\alpha)=r\sum_{i=0}^{r-1} b(\alpha_i)$. The lowest-degree term
		of $R_\alpha(x)$ is
		\[
		x^{B(\alpha)+\sum_{i=0}^{r-1}i n_i}.
		\]
		In particular, the polynomial model for $G(r,1,n)$ is a Gelfand model.
	\end{lemma}
	\begin{proof}
		Write $\lambda=\alpha_i$ and $l=l_i$. The numbers
		$t_j=\lambda_j+l-j$ are strictly decreasing. In the product defining
		$\Delta(T_i,x^r)$, the lowest-degree term of $x^{rt_a}-x^{rt_j}$
		for $a<j$ is $-x^{rt_j}$. Thus the lowest-degree term of the product is
		\[
		(-1)^{\binom l2}x^{r\sum_{j=1}^l(j-1)t_j}.
		\]
		Now $\sum_j(j-1)t_j=b(\lambda)+\binom l3$, since
		$\sum_{j=1}^l(j-1)(l-j)=\binom l3$. The constant term of
		$\Theta(T_i,x^r)$ is $(-1)^{\sum_j t_j}=(-1)^{n_i+\binom l2}$.
		The contribution of the $i$-th quotient in Theorem~\ref{malle}
		therefore begins with $(-1)^{n_i}x^{r b(\alpha_i)+i n_i}$.
		As $\sum_i n_i=n$, the signs cancel against the constant term
		$(-1)^n$ of the first product. The assertion follows from
		\eqref{series} and Theorem~\ref{first}.
	\end{proof}
	
	We next recall the shift formula of Malle in \cite[p.~669]{Malle99}.
	We include a proof to explain the factor $s_p(\alpha)$.
	
	\begin{pro}\label{shift}
		The constituents of $V_\alpha$ on restriction to $\Grpn$ have the same
		fake degree, denoted by $R_{\ta}(x)$. We have
		\begin{equation}\label{shiftformula}
			R_{\ta}(x)=\frac{1-x^{nm}}{1-x^{nr}}\,
			\frac{1}{s_p(\alpha)}\sum_{j=0}^{p-1}R_{\tau^{jm}\alpha}(x).
		\end{equation}
	\end{pro}
	\begin{proof}
		Write $K=G(r,1,n)$ and $H=\Grpn$. Fix a constituent $U$ of
		$V_\alpha|_H$. By Theorem~\ref{cliff}, each distinct $V_\beta$
		with $\beta\in\ta$ contributes one copy of $U$ on restriction, and
		no other irreducible representation of $K$ contributes. Hence
		\[
		\dim\Hom_H(U,S_k)=\sum_{\beta\in\ta}\dim\Hom_K(V_\beta,S_k).
		\]
		The invariant degrees of $K$ are $r,2r,\ldots,nr$. For $H$ the last
		degree is replaced by $nm$ (\cite{ST}). Indeed, one uses the first $n-1$
		elementary symmetric functions in $x_1^r,\ldots,x_n^r$ and the invariant
		$(x_1\cdots x_n)^m$. Applying \eqref{series} and cancelling the common
		factors gives
		\[
		R_U(x)=\frac{1-x^{nm}}{1-x^{nr}}\sum_{\beta\in\ta}R_\beta(x).
		\]
		This expression is independent of the choice of $U$. Each distinct
		$\beta$ occurs $s_p(\alpha)$ times in the sum over all $p$ shifts.
	\end{proof}
	
	\section{Multiplicities for \texorpdfstring{$G(r,p,n)$}{G(r,p,n)}}\label{multiplicities}
	\subsection{The minimizing indices}
	For $\alpha\in\Pa(r,n)$ define, for $j\in\Z/p\Z$,
	\[
	L_\alpha(j)=\sum_{i=0}^{r-1}i\,n_{(jm+i)\bmod r},\qquad
	I_\alpha=\{j:L_\alpha(j)=\min_k L_\alpha(k)\},\qquad
	u_\alpha=|I_\alpha|.
	\]
	We write $L_j=L_\alpha(j)$ when $\alpha$ is fixed.
	
	\begin{pro}\label{coeff}
		For every constituent $U$ of $V_\alpha|_{\Grpn}$ we have
		\[
		b(U)=B(\alpha)+\min_j L_j,\qquad
		a(U)=\frac{u_\alpha}{s_p(\alpha)}.
		\]
	\end{pro}
	\begin{proof}
		In \eqref{shiftformula} we may replace $j$ by $-j$, since both run
		through $\Z/p\Z$. The $i$-th component of $\tau^{-jm}\alpha$ is
		$\alpha_{(jm+i)\bmod r}$. A shift leaves $B(\alpha)$ unchanged.
		Lemma~\ref{initial} therefore gives $x^{B(\alpha)+L_j}$ as the
		lowest-degree term of $R_{\tau^{-jm}\alpha}(x)$. Precisely $u_\alpha$
		summands contribute at the smallest exponent. The quotient
		$(1-x^{nm})/(1-x^{nr})$ has constant term one at zero. This proves
		both assertions.
	\end{proof}
	
	In particular, $\NV$ is a Gelfand model if and only if
	$u_\alpha=s_p(\alpha)$ for every $\alpha$. To count the minimizing
	indices, let
	\[
	A_j=\sum_{i=0}^{m-1}n_{jm+i}\qquad(0\leq j<p)
	\]
	be the number of boxes in row $j$ of the array in Section~\ref{crg}.
	Extend $A_j$ and $L_j$ periodically with period $p$.
	When the first row is moved to the end, every box loses weight $m$
	and each box in the moved row gains an additional $r$. Thus
	\begin{equation}\label{diff}
		L_{j+1}-L_j=rA_j-mn=m(pA_j-n).
	\end{equation}
	Adding $k$ consecutive differences, we obtain
	\begin{equation}\label{sum}
		L_{j+k}-L_j=m\left(p\sum_{h=0}^{k-1}A_{j+h}-kn\right).
	\end{equation}
	Consequently the row sums determine $I_\alpha$. The stabilizer, however,
	depends on the partitions and their positions within the rows.
	
	\begin{lemma}\label{bound}
		Let $d=\gcd(p,n)$ and $q=p/d$. Then $s_p(\alpha)\mid d$ and
		$s_p(\alpha)\mid u_\alpha$. Moreover, all elements of $I_\alpha$ are
		congruent modulo $q$. In particular, $u_\alpha\leq d$.
	\end{lemma}
	\begin{proof}
		The stabilizer acts freely on the $r$ component positions. The partitions
		are constant on its orbits, so $s_p(\alpha)$ divides $n$ as well as $p$.
		Identify $\tau^{hm}$ with $h\in\Z/p\Z$. If $\tau^{hm}$ fixes $\alpha$,
		then $n_{i+hm}=n_i$ for all $i$ (indices modulo $r$). Hence
		$L_{j+h}=L_j$ for every $j$. Thus $I_\alpha$ is a union of cosets of
		the stabilizer. Its action by translation is free, since $j+h=j$ implies
		$h=0$ in $\Z/p\Z$. This proves the second divisibility.
		Finally, if $L_{j+k}=L_j$, then \eqref{sum} gives $p\mid kn$, that is,
		$q\mid k$. Each residue class modulo $q$ has $d$ elements in $\Z/p\Z$.
	\end{proof}
	
	\subsection{The largest multiplicity}
	\begin{thm}\label{maximum}
		For $n\geq2$ we have
		\[
		M(r,p,n)=
		\begin{cases}
			n-1,& r=p\text{ and }n\mid p,\\
			\gcd(p,n),&\text{otherwise}.
		\end{cases}
		\]
		For $n=1$ we have $M(r,p,1)=1$.
	\end{thm}
	\begin{proof}
		Put $d=\gcd(p,n)$, $q=p/d$ and $t=n/d$. Proposition~\ref{coeff}
		and Lemma~\ref{bound} give $1\leq M(r,p,n)\leq d$. This settles
		$d=1$, including $n=1$. Suppose $d>1$.
		
		We first prescribe the row sums
		\begin{equation}\label{period}
			A_0=A_q=\cdots=A_{(d-1)q}=t,
			\qquad A_j=0\quad\text{if }q\nmid j.
		\end{equation}
		By \eqref{sum}, $L_{aq}=L_0$ for $0\leq a<d$, since $pt=qn$.
		For $0<h<q$ the same equation gives
		\[
		L_{aq+h}-L_{aq}=m(pt-hn)=mn(q-h)>0.
		\]
		Thus $u_\alpha=d$. We now determine when we can realise these row
		sums with trivial stabilizer.
		
		\smallskip
		\noindent\emph{Case 1. $t>1$.}
		Place the partition $(1^t)$ in column zero of row zero and $(t)$ in
		column zero of each of the other occupied rows. Leave all remaining
		positions empty. The unique occurrence of $(1^t)$ forces the stabilizer
		to be trivial. Thus $M(r,p,n)=d$.
		
		\smallskip
		\noindent\emph{Case 2. $t=1$ and $m>1$.}
		Place the single box of row zero in column one. In each of the other
		occupied rows place the box in column zero. A stabilizing shift must
		fix the unique occupied position in column one. Again $s_p(\alpha)=1$
		and $M(r,p,n)=d$.
		
		\smallskip
		\noindent\emph{Case 3. $t=m=1$.}
		Here $r=p$, $d=n$ and $p=nq$. Suppose first that $u_\alpha=n$.
		By Lemma~\ref{bound}, after rotating the rows we may assume
		$I_\alpha=\{0,q,\ldots,(n-1)q\}$. For each $a$, equation~\eqref{sum}
		with $j=aq$ and $k=q$ gives
		\[
		\sum_{h=0}^{q-1}A_{aq+h}=1.
		\]
		If $A_{aq}=0$, equation~\eqref{diff} gives $L_{aq+1}<L_{aq}$,
		contrary to minimality. Hence the unique box of each interval lies in
		its first row. Since there is only one column, the entire multipartition
		is fixed by $\tau^q$. Thus $s_p(\alpha)=n$ and $a(U)=1$.
		If $u_\alpha<n$, then $a(U)\leq n-1$ directly. This proves the upper
		bound $n-1$ in this case.
		
		For $n=2$ the upper bound is one, so equality holds. For $n\geq3$ take
		$\alpha_0=(2)$, $\alpha_{aq}=(1)$ for $2\leq a\leq n-1$ and all
		other components empty. The stabilizer is trivial. For $1\leq k\leq 2q$,
		\eqref{sum} gives $L_k-L_0=n(2q-k)$. On every subsequent interval
		starting at $aq$, $2\leq a\leq n-1$, we have
		$L_{aq+h}-L_{aq}=n(q-h)$ for $1\leq h\leq q$.
		Consequently $I_\alpha=\{0,2q,3q,\ldots,(n-1)q\}$ has $n-1$ elements.
		This proves the lower bound.
	\end{proof}
	
	\begin{cor}\label{classification}
		The polynomial model for $\Grpn$ is a Gelfand model if and only if
		$\gcd(p,n)=1$ or $n=2$ and $r=p$.
	\end{cor}
	\begin{proof}
		By Theorem~\ref{first} the required condition is $M(r,p,n)=1$.
		The assertion follows from Theorem~\ref{maximum}.
	\end{proof}
	
	\begin{remark}[Classical Weyl groups]\label{classical}
		For type $A_{n-1}$, our representation of $G(1,1,n)=\mathfrak{S}_n$ is the
		direct sum of the reflection representation $V_0$ and a trivial line.
		Adjoining a fixed variable $z$ replaces $\sym(V_0^*)$ by
		$\sym(V_0^*)\otimes\C[z]$. At the first occurrence of $U$, only the
		constant term in $z$ can contribute. Thus removing the trivial line
		changes neither the degree nor the multiplicity of the first occurrence.
		
		Theorem~\ref{maximum} gives $M(1,1,n)=M(2,1,n)=1$ in types $A$ and $B$.
		In type $D_n$, for $n\geq4$, it gives $M(2,2,n)=\gcd(2,n)$.
		For even $n$, Lemma~3.2 of \cite{GO} exhibits a constituent of
		multiplicity two. Theorem~\ref{maximum} shows that two is the maximum.
	\end{remark}
	
	\begin{example}
		Consider $G(4,2,2)$. For
		$\alpha=((1),\varnothing,\varnothing,(1))$ the two rows have one
		box each, but the boxes lie in different columns. Thus $L_0=L_1=3$
		and $s_p(\alpha)=1$. In fact, $R_\alpha(x)=x^3(1+x^4)$, and
		\eqref{shiftformula} gives $R_{\ta}(x)=2x^3$. In contrast, when
		$r=p$ there is only one column. The groups $G(p,p,2)$ are dihedral,
		in agreement with \cite{GO}.
	\end{example}
	
	\begin{pro}\label{two}
		Whenever the polynomial model for $\Grpn$ fails to be a Gelfand model,
		some irreducible representation occurs in it with multiplicity exactly two.
	\end{pro}
	\begin{proof}
		Keep the notation $d,q,t$ of Theorem~\ref{maximum}. If $d=2$ the
		assertion follows from the upper bound and the hypothesis. Suppose
		$d>2$. Take $\alpha_0=(t)$ and $\alpha_{mq}=((d-1)t)$, leaving all
		other components empty. These partitions have different sizes, so
		$s_p(\alpha)=1$. Only rows $0$ and $q$ are occupied. By \eqref{sum},
		\[
		L_k-L_0=
		\begin{cases}
			mn(q-k),&1\leq k\leq q,\\
			mn(p-k),&q< k<p.
		\end{cases}
		\]
		Hence $I_\alpha=\{0,q\}$ and Proposition~\ref{coeff} gives the result.
	\end{proof}
	
	\section{The exceptional groups}\label{exceptional}
	Let $G_k$ denote the exceptional group with Shephard--Todd number $k$,
	$4\leq k\leq37$, and let $V$ be its reflection representation.
	
	\begin{thm}\label{exceptionalthm}
		The polynomial model for $G_k$ is a Gelfand model precisely for
		\[
		k\in\{4,6,8,12,13,14,20,22,23,24,28,30,35\}.
		\]
	\end{thm}
	\begin{proof}
		The real groups $G_{23}$, $G_{28}$, $G_{30}$, $G_{35}$, $G_{36}$ and
		$G_{37}$ have types $H_3$, $F_4$, $H_4$, $E_6$, $E_7$ and $E_8$,
		respectively. By \cite[Theorem~4.1]{GO}, precisely the first four
		have the required property. We include all six in the calculation
		below to determine the multiplicities as well.
		
		For each $G_k$ we use the fake degrees in the CHEVIE tables for
		GAP3 (\cite{Tables}). For a character $\chi$ with fake degree $F_\chi(x)$
		in these tables, put
		\[
		b_\chi=\min\{j:[x^j]F_\chi(x)\ne0\},\qquad
		a_\chi=[x^{b_\chi}]F_\chi(x).
		\]
		Here $[x^j]$ denotes the coefficient of $x^j$. In the notation
		$\phi_{d,b}$, $d=\chi(1)$ and $b=b_\chi$. The tables use $\sym(V)$,
		whereas we use $\sym(V^*)$. Since $\sym^j(V^*)$ is dual to
		$\sym^j(V)$, the lowest coefficient for $\chi$ gives the multiplicity of
		$\chi^\vee$ in our model. Duality permutes the irreducible characters
		and hence preserves the counts and maxima below.
		
		Write $c_k=|\Irr(G_k)|$. For each of the $c_k$ fake degrees, take the
		coefficient of its least power of $x$. Counting those coefficients
		greater than one and taking the largest coefficient give, respectively,
		\[
		e_k=\#\{\chi:a_\chi>1\},\qquad M_k=\max_\chi a_\chi.
		\]
		For example, for $G_5$ the fake degree of $\phi_{3,6}$ is
		$2x^6+x^{12}$. The other twenty fake degrees all have first coefficient
		one. Thus $e_5=1$ and $M_5=2$.
		
		The table\footnote{The GAP3 functions \texttt{FakeDegrees} and \texttt{CharParams}
			give the polynomials and the corresponding character parameters.} records one character $\chi$ attaining $M_k$ whenever
		$e_k>0$. Different characters can have the same degree $d$ and the same
		$b$-invariant. We checked that each pair $(d,b)$ used in the table or
		in the lists below occurs exactly once among the character parameters
		of its group. Thus none of these labels requires a prime.
		A dash means that every character attains $M_k=1$.%

		\begin{center}
			\footnotesize
			\begin{tabular}{@{}rrrrc@{\qquad\qquad}rrrrc@{}}
				\toprule
				$k$&$c_k$&$e_k$&$M_k$&$\chi$&$k$&$c_k$&$e_k$&$M_k$&$\chi$\\
				\cmidrule(r){1-5}\cmidrule(l){6-10}
				4 & 7 & 0 & 1 & --- & 21 & 54 & 1 & 2 & $\phi_{6,15}$ \\
				5 & 21 & 1 & 2 & $\phi_{3,6}$ & 22 & 18 & 0 & 1 & --- \\
				6 & 14 & 0 & 1 & --- & 23 & 10 & 0 & 1 & --- \\
				7 & 42 & 13 & 3 & $\phi_{3,12}$ & 24 & 12 & 0 & 1 & --- \\
				8 & 16 & 0 & 1 & --- & 25 & 24 & 1 & 2 & $\phi_{9,7}$ \\
				9 & 32 & 1 & 2 & $\phi_{4,9}$ & 26 & 48 & 5 & 2 & $\phi_{8,12}$ \\
				10 & 48 & 7 & 2 & $\phi_{3,16}$ & 27 & 34 & 5 & 2 & $\phi_{9,13}$ \\
				11 & 96 & 43 & 4 & $\phi_{4,25}$ & 28 & 25 & 0 & 1 & --- \\
				12 & 8 & 0 & 1 & --- & 29 & 37 & 6 & 2 & $\phi_{16,15}$ \\
				13 & 16 & 0 & 1 & --- & 30 & 34 & 0 & 1 & --- \\
				14 & 24 & 0 & 1 & --- & 31 & 59 & 4 & 2 & $\phi_{20,19}$ \\
				15 & 48 & 10 & 2 & $\phi_{2,21}$ & 32 & 102 & 10 & 2 & $\phi_{45,26}$ \\
				16 & 45 & 1 & 2 & $\phi_{5,16}$ & 33 & 40 & 2 & 2 & $\phi_{45,12}$ \\
				17 & 90 & 14 & 2 & $\phi_{4,30}$ & 34 & 169 & 55 & 4 & $\phi_{729,28}$ \\
				18 & 135 & 44 & 3 & $\phi_{5,36}$ & 35 & 25 & 0 & 1 & --- \\
				19 & 270 & 164 & 6 & $\phi_{6,63}$ & 36 & 60 & 3 & 2 & $\phi_{280,18}$ \\
				20 & 27 & 0 & 1 & --- & 37 & 112 & 4 & 2 & $\phi_{2100,28}$ \\
				\bottomrule
			\end{tabular}
		\end{center}
		In particular, for $E_7$ and $E_8$ the maximum is two. The characters
		attaining it in the two cases are
		\[
		\begin{aligned}
			E_7&\quad \phi_{280,9},\ \phi_{512,12},\ \phi_{280,18},\\
			E_8&\quad \phi_{2100,16},\ \phi_{5600,19},\ \phi_{2688,20},\ \phi_{2100,28}.
		\end{aligned}
		\]
		Thus $E_7$ and $E_8$ have the same maximum multiplicity as $D_{2l}$
		for $l\geq2$, where Lemma~3.2 of \cite{GO} gives the lower bound and
		Theorem~\ref{maximum} gives the upper bound (see Remark~\ref{classical}).
		
		By \eqref{series} and Theorem~\ref{first}, the desired groups are
		precisely those with $e_k=0$. Reading these rows gives the stated list.
	\end{proof}
	
	\begingroup
	\small
	\setlength{\parskip}{0pt}
	\let\oldbib\thebibliography
	\renewcommand{\thebibliography}[1]{\oldbib{#1}\setlength{\itemsep}{2pt}\setlength{\parskip}{0pt}}
	\bibliographystyle{plain}
	\bibliography{GMCRG_Labels}
	\endgroup
	\Addresses
\end{document}